\documentclass[oneside,reqno]{amsart}
\usepackage{graphicx}
\usepackage[textwidth=16cm]{geometry}
\usepackage{xcolor}
\usepackage{enumitem}
\usepackage{amsmath, amsfonts, amssymb, amsthm}
\usepackage[hidelinks]{hyperref}

\newtheorem{theorem}{Theorem}[section]
\newtheorem{proposition}[theorem]{Proposition}

\newtheorem{remark}[theorem]{Remark}
\newtheorem{lemma}[theorem]{Lemma}

\renewcommand{\Re}{\ensuremath \mathrm{Re}}
\renewcommand{\Im}{\ensuremath \mathrm{Im}}
\newcommand{\R}{\ensuremath \mathbb{R}}
\newcommand{\bH}{\ensuremath \mathbb{H}}

\title{Moment-free Constant Mean Curvature Immersions And Bonnet Pairs}
\author{Tim Hoffmann, Alec Payne, Andrew O. Sageman-Furnas, and Gudrun Szewieczek}
\date{\today}

\begin{document}

\begin{abstract}
We relate the conservation laws of a nonzero constant mean curvature (CMC) immersion in Euclidean three-space to the global construction of a Bonnet pair, which are two noncongruent immersions with the same induced metric and mean curvature function.

We prove that a CMC immersion of a compact Riemann surface of positive genus has trivial moment classes (vanishing force and torque around every cycle) if and only if it gives rise to a Bonnet pair with the same topology.

This suggests an approach to finding higher genus compact Bonnet pairs by constructing moment-free CMC immersions of higher genus. Our work is motivated by the recent results showing that Bonnet pair tori exist and that moment-free CMC cylinders exist.
\end{abstract}

\maketitle

\section{Introduction}
We consider smooth conformal immersions into Euclidean three-space of a compact Riemann surface $M$ of genus $g \geq 0$. A conformal immersion $f: M \to \R^3$ is called \emph{CMC} if its mean curvature function is a constant $H \neq 0$. Two noncongruent, conformal immersions $f^+, f^-: M \to \R^3$ form a \emph{Bonnet pair} if they have the same induced metric $|df^+|^2 = |df^-|^2$ and the same mean curvature function $H^+ = H^-$. We relate the global theories of CMC immersions and Bonnet pairs. 

The following is known when $M$ is compact. For $g = 0$, the only CMC immersion is the round sphere~\cite{Hopf1989}; and Bonnet pairs do not exist~\cite{LawTri}. For $g = 1$, there is a classification of CMC tori into a countable hierarchy~\cite{PS1989} starting with Wente tori~\cite{Wente1986}; and the first examples of Bonnet pair tori were recently constructed~\cite{compact-bonnet-tori}. For genus $g > 1$, there are constructions of CMC immersions that fuse opened up Wente tori~\cite{Kapouleas1995_fusing}; and it is unknown if Bonnet pairs exist.

Bonnet pairs are encoded by particular closed $\mathbb{R}^3$-valued $1$-forms $\beta^+_{\epsilon}, \beta^-_{\epsilon}$ on so-called isothermic surfaces, which generalize CMC surfaces (see Theorem \ref{thm:KPP} and~\cite{KPP}). In this article, we characterize when $\beta^+_{\epsilon}, \beta^-_{\epsilon}$ are exact on a compact CMC immersion of genus $g>0$, so it gives rise to a Bonnet pair of the same topology. The conservation laws governing CMC immersions lead to two $\R^3$-valued homological invariants around every cycle, called \emph{force} and \emph{torque}~\cite{KorevaarKusnerSolomon1989Structure,Kusner1991Bubbles,KorevaarKusner1993}, which are encoded cohomologically by the force form $\omega$ and torque form $\sigma$. Our key insight is that for each $\epsilon \in \mathbb{R} \setminus \{ 0 \}$,
\begin{align}
    [\beta^+_{\epsilon}] = 2H [\sigma] - 2\epsilon [\omega] \quad \text{ and } \quad [\beta^-_{\epsilon}] = 2H [\sigma] + 2\epsilon [\omega].
\end{align}
Hence, $\beta^+_{\epsilon}, \beta^-_{\epsilon}$ are exact if and only if $\omega, \sigma$ are exact, so these CMC invariants encode the periodicity conditions of the corresponding Bonnet pair. We thus call a CMC immersion \emph{moment-free} if the force and torque vanish around every cycle, and can state our main theorem. 

\begin{theorem}
\label{thm:main}
    Let $M$ be a compact Riemann surface of genus $g > 0$. A constant mean curvature immersion $f: M \to \R^3$ is moment-free if and only if it gives rise to a Bonnet pair $f^+, f^-: M \to \R^3$.
\end{theorem}

Smyth and Tinaglia asked whether there exist non-simply connected CMC immersions that are moment-free~\cite{SmythTinaglia}. The first examples were only recently constructed~\cite{moment-pairs-2026}, revealing unexplored regions of the moduli space of CMC immersions. Moreover, our characterization proves that Wente tori do not give rise to Bonnet pair tori because they are not moment-free (their figure-eight generator has nonzero torque~\cite[Remark 3.5]{BreinerKapouleasKleene2022}).

The important open question is therefore:

\begin{center}
\emph{Do there exist compact CMC immersions of genus $g>0$ that are moment-free?}
\end{center}

\noindent If yes, then one immediately has the corresponding compact Bonnet pairs. The formidable task of constructing higher genus Bonnet pairs may therefore be approached by studying the corresponding elliptic problem of finding constant mean curvature immersions satisfying moment-free constraints.

\begin{remark} We emphasize that our contribution is on global theory with a view toward tackling the higher genus setting. Relationships between CMC conservation laws and the retraction form for isothermic surfaces have recently been observed~\cite{isothermic-conservationlaws-matrix-2025}. The retraction form has also recently been linked to the differentials of Bonnet pairs~\cite{bonnet-iso-retraction}, but that approach requires the CMC immersion to be umbilic-free in order for the Bonnet pairs to be smooth immersions. Higher genus CMC immersions must have isolated umbilic points. Here, we overcome this significant challenge.
\end{remark}

\subsection*{Acknowledgements} \hfill\\
This work was partially supported by the Austrian Science Fund (FWF 10.55776/PAT2599325, GS) and by the Simons Foundation Travel Support for Mathematicians (SFI-MPS-TSM-00025143, ASF).

\section{Preliminaries}
\subsection{Force and Torque}
The force and torque (also called flux invariants~\cite[Section 3]{cmcsurveybook}) of a constant mean curvature immersion are $\R^3$-valued homological invariants, which arise from underlying conservation laws and balancing conditions ~\cite{KorevaarKusnerSolomon1989Structure,Kusner1991Bubbles,KorevaarKusner1993}. They also play a prominent role in gluing constructions for higher genus examples~\cite{kapouleas1990complete,Kapouleas1995_fusing}. For an overview, see~\cite{BreinerKapouleasKleene2022}. The force and torque can be computed by integrating closed one-forms, as follows.
 
\begin{theorem}[\mbox{\cite[\S 4]{SmythTinaglia}}]
\label{thm:SmythTinagliaForceAndTorqueForms}
    Let $f: M \to \R^3$ be an immersion with constant mean curvature $H$ and Gauss map $n: M \to \mathbb{S}^2$. The \emph{force form} $\omega$ and \emph{torque form} $\sigma$ are closed $1$-forms given by
    \begin{align}
    \label{eq:cmcForceForm}
        \omega &:= (H f + n) \times df, \\
    \label{eq:cmcTorqueForm}
        \sigma &:= \frac13 f \times (2 (Hf + n) \times df + n \times df).
    \end{align}
    The force and torque around each cycle $\gamma$ in $M$ are computed by $\int_\gamma \omega$ and $\int_\gamma \sigma$, respectively. The force and torque only depend on the homology class $[\gamma]$ of $\gamma$.
\end{theorem}

\noindent Simply connected domains always have vanishing force and torque. Hence, our focus is on the case when $M$ is compact with genus $g >0$.

\subsection{Bonnet Pairs from CMC Immersions}
We use the description of Bonnet pairs in terms of quaternionic surface theory and their relation to a generalization of constant mean curvature immersions called isothermic immersions, see~\cite{PeditPinkall1998,KPP}.

Let $\bH \cong \R^4$ denote the quaternions and identify Euclidean 3-space with the purely imaginary quaternions $\R^3 \cong \Im \bH$. 
For $v, w \in \Im \bH \cong \R^3$ and $r, s \in \Re\bH \cong \R$, we have quaternionic conjugation $\overline{r + v} = r - v$ and the quaternionic product
\begin{align}
    (r + v)(s + w) &= rs -\langle v, w \rangle + sv + rw + v \times w.
\end{align}
Each quaternion induces a scaled rotation of $\R^3$: for each $q \in \bH \setminus \{ 0 \}$, the map $v \mapsto \bar q v q$ induces an orientation-preserving similarity of $\mathbb{R}^3$ with scale factor $|q|^2$ and rotation axis parallel to $\Im\, q$. Moreover, the wedge product of $\mathbb{H}$-valued $1$-forms $\alpha, \beta \in \Omega(M, \bH)$ is defined by
\begin{align}
        \alpha \wedge \beta (X_1, X_2) &= \alpha(X_1) \beta(X_2) - \alpha(X_2) \beta(X_1),
\end{align}
and satisfies the following properties for all functions $h: M \to \bH$.
\begin{align}
\label{eq:propertiesOfQuaternionicOneForms}
    \overline{\alpha \wedge \beta} = - \overline{\beta} \wedge \overline{\alpha}, \quad &  \alpha h \wedge \beta = \alpha \wedge h \beta, \\ 
    d(h \alpha) = dh \wedge \alpha + h d\alpha, \quad &
    d(\alpha h) = d\alpha h - \alpha \wedge dh.
\end{align}
We say that a conformal immersion $f: M \to \R^3 \cong \Im \bH$ is \emph{isothermic} if there exists a non-trivial closed $1$-form $\tau \in \Omega(M, \Im \bH)$ such that 
\begin{align}
df \wedge \tau  = 0.    
\end{align}
If, in addition, there exists a map $f^\star: M \to \Im \bH \cong \mathbb{R}^3$ such that $df^\star = \tau$, then we call $f^\star$ a Christoffel dual of $f$. Note that when $M$ is not simply connected, a Christoffel dual $f^\star$ may not exist because the isothermic immersion may have a closed $1$-form $\tau$ that is not exact on $M$.

There is a deep relationship between isothermic immersions with Christoffel duals and Bonnet pairs~\cite{Bianchi1903, KPP,quaternions-spinors-surfaces2002,Bob_Bonnet2008, compact-bonnet-tori, bonnet-iso-retraction}.

\begin{theorem}[\cite{KPP}]\label{thm:KPP}
Let $f: M \to \R^3$ be an isothermic immersion that admits a Christoffel dual $f^\star: M \to \R^3$. Then for each $\epsilon \neq 0$, the $1$-forms $\beta^+_{\epsilon}, \beta^-_{\epsilon} \in \Omega(M, \R^3)$ defined by
\begin{align}
\label{eq:BonnetPairOneForms}
    \beta^+_{\epsilon} := (\epsilon - f^\star) df (\epsilon + f^\star) \quad \text{ and } \quad    \beta^-_{\epsilon} := (-\epsilon - f^\star) df (-\epsilon + f^\star)
\end{align}
are closed $1$-forms. If, in addition, they are exact $1$-forms on $M$, then there exist immersions $f^+_{\epsilon}, f^-_{\epsilon}
: M \to \R^3$ with $df^+_{\epsilon} = \beta^+_{\epsilon}, df^-_{\epsilon} = \beta^-_{\epsilon}$ such that $f^+_{\epsilon}$ and $f^-_{\epsilon}$ form a Bonnet pair.
\end{theorem}

\begin{remark}
When $M$ is not simply connected, an isothermic immersion may not have a Christoffel dual, and therefore the $1$-forms $\beta^+_{\epsilon}, \beta^-_{\epsilon}$ cannot be defined. When $M$ is simply connected, every Bonnet pair arises from integrating $\beta^+_{\epsilon}, \beta^-_{\epsilon}$~\cite{KPP}.
\end{remark}

Every compact CMC immersion of genus $g > 0$ is isothermic and always has a Christoffel dual.
\begin{proposition}
    Let $f: M \to \R^3$ be a compact CMC immersion of genus $g > 0$ and Gauss map $n: M \to \mathbb{S}^2$. Then $f^\star := Hf + n$ is a Christoffel dual of $f$. 
\end{proposition}
\begin{proof}
    Since $H\neq0$ is constant, one verifies that $f$ is isothermic with $\tau = H df + dn$.
\end{proof}

\begin{remark}
Note that when $M$ has genus $g > 1$, the smooth map $f^\star$ is not an immersion because $df^\star = \tau = H df + dn$ vanishes at the isolated umbilic points of the CMC immersion $f$. Nevertheless, for each $\epsilon \neq 0$, the Bonnet pair forms~\eqref{eq:BonnetPairOneForms} satisfy $|\beta^\pm_{\epsilon}|^2 = (\epsilon^2 + |f^\star|^2)^2 |df|^2$ so when they are exact on $M$ they give rise to smooth immersions.
\end{remark}

Thus, one can define the closed $1$-forms $\beta^+_{\epsilon}, \beta^-_{\epsilon}$ \eqref{eq:BonnetPairOneForms} for every CMC immersion. Our goal is to prove that a CMC immersion is moment-free if and only if these $1$-forms are exact, producing Bonnet pairs with the topology of $M$.

\section{Proof of Main Theorem}
To prove Theorem~\ref{thm:main}, we relate the $1$-forms $\beta^+_{\epsilon}, \beta^-_{\epsilon}$~\eqref{eq:BonnetPairOneForms} on a CMC immersion to the force form~$\omega$~\eqref{eq:cmcForceForm} and torque form $\sigma$~\eqref{eq:cmcTorqueForm}. We start by expanding \eqref{eq:BonnetPairOneForms} to find
\begin{align}
    \beta^+_{\epsilon} = \epsilon^2 df + \epsilon \left(df f^\star - f^\star df \right) - f^\star df f^\star, \\
    \beta^-_{\epsilon} = \epsilon^2 df - \epsilon \left(df f^\star - f^\star df \right) - f^\star df f^\star.
\end{align}
Now, we note that 
\begin{align}
     \beta^+_{\epsilon} + \beta^-_{\epsilon} &= 2 \left( \epsilon^2 df - f^\star df f^\star \right), \\
    \beta^+_{\epsilon} - \beta^-_{\epsilon} &= 2 \epsilon \left( df f^\star - f^\star df  \right).
\end{align}
Note that for a CMC immersion $f: M \to \R^3$, we have that $\epsilon^2 df - f^\star df f^\star$ is exact if and only if $f^\star df f^\star$ is exact, and so the exactness of $\beta^+_{\epsilon}$ and $\beta^-_{\epsilon}$ is independent of the nonzero real parameter $\epsilon$.

Thus, we find $\beta^+_{\epsilon}$ and $\beta^-_{\epsilon}$ are exact on $M$ if and only if $df f^\star - f^\star df$ and $f^\star df f^\star$ are both exact. Our key insight is therefore given by the following lemma.

\begin{lemma}
\label{lem:ForceAndTorqueAgreeWithCMCDefinition}
    Let $f: M \to \R^3$ be a compact CMC immersion of genus $g > 0$, Gauss map $n: M \to \mathbb{S}^2$, and set $f^\star := Hf + n$. Then,
    \begin{enumerate}[label=(\roman*)]
        \item \label{item1:lem:ForceAndTorqueAgreeWithIsothermicDefinition}
        the constant mean curvature force form $\omega$~\eqref{eq:cmcForceForm} is given by 
        \begin{align}
        \label{eq:forceFormAsEpsTerm}
            \omega = -\frac{1}{2}(df f^\star - f^\star df),
\end{align}
 and so for every cycle $\gamma$ in $M$ we have $
            \int_\gamma \omega = -\frac{1}{2}\int_\gamma (df f^\star -f^\star df)$.
        \item \label{item2:lem:ForceAndTorqueAgreeWithIsothermicDefinition}
        the constant mean curvature torque form $\sigma$ \eqref{eq:cmcTorqueForm} is cohomologous to $-\frac{1}{2H} f^\star df f^\star$, 
        \begin{align}
        \label{eq:torqueFormCohomologousEpsSquaredTerm}
                \sigma - \left(-\frac{1}{2H} f^\star df f^\star\right) = d\left(\frac H 6 f^3 + \frac{1}{2H} f\right),
        \end{align}
        and so for every cycle $\gamma$ in $M$ we have
        $
            \int_\gamma \sigma = -\frac{1}{2H} \int_\gamma f^\star df f^\star.
        $
    \end{enumerate}
\end{lemma}
\begin{proof} We start by proving ~\textit{\ref{item1:lem:ForceAndTorqueAgreeWithIsothermicDefinition}}.
By definition $\omega = (Hf + n )\times df$. So, with $f^\star = Hf + n$, we have $\omega = f^\star \times df = - df \times f^\star = -\frac12 (df f^\star - f^\star df)$.

To prove ~\textit{\ref{item2:lem:ForceAndTorqueAgreeWithIsothermicDefinition}} we show that the torque form $\sigma$ satisfies 
    \begin{align}
    \label{eq:torqueFormEqn}
        \sigma + \frac H 3 d(f^3) = H f^2 df + \Im(f n df),
    \end{align}
and also that the form $f^\star df f^\star$ satisfies
    \begin{align}
        \label{eq:fStardffStarEqn}
        \frac{H^2 d (f^3) + df -f^\star df f^\star}{2H} &= H f^2 df + \Im(f n df).
    \end{align}
Then, subtracting \eqref{eq:fStardffStarEqn} from \eqref{eq:torqueFormEqn} we see that $\sigma$ is cohomologous to $-\frac{1}{2H} f^\star df f^\star$ because
\begin{align}
    \sigma - \left(-\frac{1}{2H} f^\star df f^\star\right) = d\left(\frac H 6 f^3 + \frac{1}{2H} f\right).
\end{align}

It remains to prove \eqref{eq:torqueFormEqn} and \eqref{eq:fStardffStarEqn}. Note that $f^\star = Hf + n$, $ndf = n \times df$, $n^2 = -1$, and 
\begin{align}
    d(f^3) &= f^2 df + f df f + df f^2 = 2 f^2 df + f df f.
\end{align}
We compute \eqref{eq:torqueFormEqn} as follows:
\begin{align}
    3 \sigma &= f \times (2 f^\star \times df + n \times df) \\
            &= f \times ((f^\star df - df f^\star) + ndf) \\
            &= f \times ((Hf + n) df - df (Hf + n) + ndf) \\
            &= f \times (H f df + n df - H df f - df n + ndf) \\
            &= f \times (H (f df - df f) + 3 ndf) \\
            &= \Im (H f^2 df - H f df f + 3 fndf) \\
            &= \Im (H f^2 df + H (2 f^2 df - d(f^3)) + 3 f n df) \\
            &= 3 H f^2 df - H d(f^3) + 3 \Im (f n df). 
\end{align}
We compute \eqref{eq:fStardffStarEqn} as follows:
\begin{align}
    f^\star df f^\star &= (Hf + n) df (Hf+n) \\
        &= H^2 f df f + H( f df n + n df f) + n df n \\
        &= H^2 (d(f^3) - 2 f^2 df) + 2 H \Im (f df n) - df n^2 \\
        &= H^2 (d(f^3) - 2 f^2 df) + 2 H \Im (f df n) + df \\
        &= H^2 d(f^3) + df - 2 H( H f^2 df + \Im ( f n df )).
\end{align}
\end{proof}

Now, we apply \eqref{eq:forceFormAsEpsTerm} and \eqref{eq:torqueFormCohomologousEpsSquaredTerm} from Lemma~\ref{lem:ForceAndTorqueAgreeWithCMCDefinition} to find
\begin{align}
        \beta^\pm_{\epsilon} = 2 H \sigma \mp 2 \epsilon\, \omega + d \left( (\epsilon^2 - 1) f - \frac{H^2}{3} f^3\right).
\end{align}
Summarizing in terms of cohomology classes, we have:
\begin{align}[\beta^+_{\epsilon}] &= 2 H [\sigma] - 2 \epsilon [\omega], \\
    [\beta^-_{\epsilon}] &= 2 H[\sigma] + 2 \epsilon [\omega].
\end{align}

Therefore, the Bonnet pair $1$-forms $\beta^+_{\epsilon}$ and $\beta^-_{\epsilon}$ are exact if and only if both the force form $\omega$ and torque form $\sigma$ are exact.

We conclude the proof of Theorem~\ref{thm:main} by considering a compact Riemann surface $M$ of genus $g > 0$. Indeed, we find that a constant mean curvature immersion $f: M \to \mathbb{R}^3$ is moment-free (i.e., both force and torque forms are exact on $M$) if and only if both $\beta^+_{\epsilon}$ and $\beta^-_{\epsilon}$ are exact. By Theorem \ref{thm:KPP}, this implies that they are the differentials of a smooth immersed Bonnet pair $f^+_{\epsilon}, f^-_{\epsilon}: M \to \mathbb{R}^3$. Since exactness of $\beta^\pm_{\epsilon}$ does not depend on the choice of nonzero real parameter $\epsilon$, we have an $\mathbb{R} \setminus \{ 0 \}$ worth of Bonnet pairs from each moment-free CMC immersion.

On the other hand, if $f$ gives rise to a Bonnet pair $f^+_{\epsilon}, f^-_{\epsilon}$ for some $\epsilon \neq 0$, then $\beta^+_{\epsilon}, \beta^-_{\epsilon}$ are both exact. We conclude that $\omega$ and $\sigma$ are exact, so $f$ is moment-free.

\bibliographystyle{alpha}
\bibliography{references}
\noindent\\[12pt]\begin{minipage}{16cm}
\textbf{Tim Hoffmann}, \href{mailto:tim.hoffmann@ma.tum.de}{tim.hoffmann@ma.tum.de}
\\
Technische Universit\"at M\"unchen, TUM School of Computation, Information and Technology, Department of Mathematics, 85748 Garching, Germany.
\end{minipage}
\noindent\\[12pt]\begin{minipage}{16cm}
\textbf{Alec Payne}, \href{mailto:ap30@williams.edu}{ap30@williams.edu}
\\
Department of Mathematics, Williams College, 18 Hoxsey Street, Williamstown, MA 01267, USA.
\end{minipage}
\\[12pt]\begin{minipage}{16cm}
\textbf{Andrew O. Sageman-Furnas}, \href{mailto:asagema@ncsu.edu}{asagema@ncsu.edu}
\\Department of Mathematics, North Carolina State University, Raleigh, NC 27695, USA.
\end{minipage}
\\[12pt]\begin{minipage}{16cm}
\textbf{Gudrun Szewieczek}, \href{mailto:gudrun.szewieczek@uibk.ac.at}{gudrun.szewieczek@uibk.ac.at}
\\Department of Basic Sciences in Engineering, 
University of Innsbruck, 6020 Innsbruck, Austria.
\end{minipage}

\end{document}